\documentclass[11pt,a4paper]{article}
\usepackage[T1]{fontenc}
\usepackage{lmodern}
\usepackage[margin=23mm]{geometry}
\usepackage{amsmath,amssymb,amsthm,array,graphicx}
\usepackage{microtype,float,needspace,placeins}
\usepackage[hidelinks]{hyperref}
\hypersetup{pdftitle={A New Table of Prime Non-Split Links and Their Geometric Classification},
 pdfauthor={Kengo Kishimoto},pdflang={en},
 pdfkeywords={Link table, hyperbolic link, Seifert link, JSJ decomposition}}
\newtheorem{theorem}{Theorem}
\newtheorem{proposition}{Proposition}
\newtheorem{remark}{Remark}
\newcommand{\Lname}[1]{\textsf{#1}}

\title{A New Table of Prime Non-Split Links and Their Geometric Classification}
\author{Kengo Kishimoto}
\date{}
\begin{document}
\maketitle
\begin{abstract}
We present a new table of prime non-split links with at least two components and up to 14 crossings. Our table includes three links not listed in the Hoste--Thistlethwaite link table: one with 11 crossings and two with 12 crossings. We also classify the links by the geometric type of their exteriors and introduce a naming convention reflecting this classification.
\end{abstract}



\section{Introduction}\label{introduction}

The tabulation of knots and links has a long history. Conway introduced
his tangle notation and tabulated knots with up to 11 crossings and links
with up to 10 crossings \cite{Conway}. Rolfsen presented a table of links
with up to nine crossings, using a naming convention that incorporates
the number of components \cite{Rolfsen}. Further contributions to the
classification of links were made by Caudron \cite{Caudron} and
Doll and Hoste \cite{DollHoste}.

With the development of computer-assisted methods, link tables have been
extended to higher crossing numbers. The Hoste--Thistlethwaite (HT) link
table \cite{Hoste,KnotAtlas} is an important reference for the study of
links. SnapPy provides the exteriors of links in the HT table with up to
14 crossings \cite{SnapPyCensus}. Faullin also studied the classification
of prime links with up to 13 crossings using the Thistlethwaite lists
\cite{Faullin}.
For prime alternating links, Rankin and Flint developed an enumeration
method based on diagrammatic operations \cite{RankinFlint}. The enumeration
of prime alternating links was subsequently extended to 24 crossings by
Flint, Fontaine and Rankin \cite{Fontaine}.

In this paper, we present a new table of prime non-split links with at
least two components and up to 14 crossings. In constructing our table,
we found three links not listed in the HT table: one with 11 crossings
and two with 12 crossings. To the best of our knowledge, none of these
three omissions has been reported previously. As pointed out by Hoste \cite{Hoste}, the HT table contains duplicate
entries. In addition to identifying such duplicate entries, we found
entries representing links whose minimum crossing numbers are lower
than those indicated by their HT names.

Throughout this paper, we consider links up to ambient isotopy,
identifying each link with its mirror image and disregarding the
orientations and the order of its components. Our main results are the
following computational classification theorems.

\begin{theorem}\label{thm:classification}
Under the above equivalence convention, there are exactly 115,702 prime
non-split links with at least two components and crossing number at most
14. Table~\ref{tab:counts} gives their numbers by crossing number and
number of components.
\end{theorem}

We classify link exteriors into three types: hyperbolic exteriors,
Seifert-fibered exteriors, and exteriors that are neither hyperbolic nor
Seifert-fibered and admit a nontrivial JSJ decomposition.

\begin{theorem}\label{thm:geometry}
Among the links counted in Theorem~\ref{thm:classification}, exactly 114,796 are
hyperbolic links, 20 are Seifert links, and 886 are of JSJ type.
Table~\ref{tab:geometry} gives their numbers by crossing number and geometric type.
\end{theorem}

Drawing on Rolfsen's notation and the approach used in Burton's
knot tables \cite{Burton,Regina}, we introduce a naming convention
that incorporates the number of components, the minimum crossing number,
whether the link is alternating, and the geometric type of its exterior.
The full link table and the computational data supporting our
classification are provided separately from this paper.

\section{Comparison with Previous Link
Tables}\label{comparison-with-previous-link-tables}

\subsection{The numbers of links}\label{the-numbers-of-links}

Table~\ref{tab:counts} gives the numbers of prime
non-split links with at least two components and up to 14 crossings,
classified by crossing number and number of components. These are the counts referred to in Theorem~\ref{thm:classification}.

\begin{table}[htbp]\centering\small
\caption{Numbers of links by crossing number and number of components.}\label{tab:counts}
\begingroup
\setlength{\arrayrulewidth}{0.35pt}
\setlength{\tabcolsep}{6pt}
\renewcommand{\arraystretch}{1.12}
\begin{tabular}{|r|rrrrrr|r|}
\hline
$c\backslash m$ & 2 & 3 & 4 & 5 & 6 & 7 & Total \\
\hline
2 & 1 & 0 & 0 & 0 & 0 & 0 & 1 \\
3 & 0 & 0 & 0 & 0 & 0 & 0 & 0 \\
4 & 1 & 0 & 0 & 0 & 0 & 0 & 1 \\
5 & 1 & 0 & 0 & 0 & 0 & 0 & 1 \\
6 & 3 & 3 & 0 & 0 & 0 & 0 & 6 \\
7 & 8 & 1 & 0 & 0 & 0 & 0 & 9 \\
8 & 16 & 10 & 3 & 0 & 0 & 0 & 29 \\
9 & 61 & 21 & 1 & 0 & 0 & 0 & 83 \\
10 & 185 & 74 & 25 & 3 & 0 & 0 & 287 \\
11 & 638 & 329 & 39 & 1 & 0 & 0 & 1,007 \\
12 & 2,819 & 1,097 & 308 & 47 & 4 & 0 & 4,275 \\
13 & 11,292 & 5,743 & 1,162 & 66 & 1 & 0 & 18,264 \\
14 & 59,372 & 25,646 & 5,705 & 938 & 74 & 4 & 91,739 \\
\hline
Total & 74,397 & 32,924 & 7,243 & 1,055 & 79 & 4 & 115,702 \\
\hline
\end{tabular}
\endgroup

\end{table}

Table~\ref{tab:comparison} compares our table with the
HT table. We distinguish three kinds of differences: unlisted links,
duplicate entries, and entries representing links whose minimum crossing
numbers are lower than those indicated by their HT names.

\begin{table}[htbp]\centering\small
\caption{Comparison with the HT link table. The Duplicates column counts excess labels for link types of the indicated crossing number; nonminimal entries are counted separately.}\label{tab:comparison}
\begingroup
\setlength{\arrayrulewidth}{0.35pt}
\setlength{\tabcolsep}{6pt}
\renewcommand{\arraystretch}{1.12}
\begin{tabular}{|r|rrrr|r|}
\hline
$c$ & HT labels & Unlisted & Duplicates & Nonminimal & Our table \\
\hline
11 & 1,007 & 1 & 1 & 0 & 1,007 \\
12 & 4,276 & 2 & 1 & 2 & 4,275 \\
13 & 18,883 & 0 & 588 & 31 & 18,264 \\
14 & 95,991 & 0 & 4,012 & 240 & 91,739 \\
\hline
\end{tabular}
\endgroup

\end{table}

No differences were found for links with at most 10 crossings. At 11 and
12 crossings, we found three unlisted links, two pairs of duplicate
entries, and two nonminimal entries. At 13
and 14 crossings, we found duplicate and nonminimal entries, but no
additional unlisted links. The corresponding HT names are given in the
accompanying dataset.

Faullin \cite{Faullin} also gave the numbers of prime links with up to
13 crossings. Some of the numbers he reported differ from ours. The thesis does not
include the complete list of link codes, although it gives codes for the
nonhyperbolic links in an appendix. We therefore restrict our systematic
entry-by-entry comparison to the HT table.

\subsection{Unlisted links}\label{unlisted-links}

\begin{figure}[htbp]\centering
\begin{minipage}[t]{.32\linewidth}\centering
\parbox[c][44mm][c]{\linewidth}{\centering\includegraphics[scale=0.39]{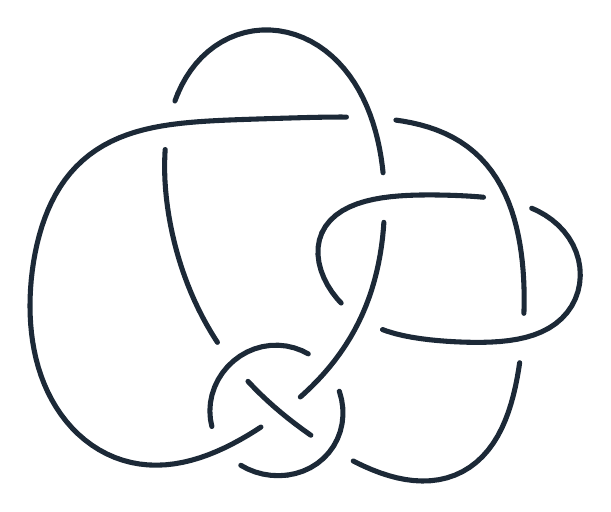}}\\[.3ex]
{\footnotesize (a) \Lname{UL11-3-01}}
\end{minipage}\hfill
\begin{minipage}[t]{.32\linewidth}\centering
\parbox[c][44mm][c]{\linewidth}{\centering\includegraphics[scale=0.41]{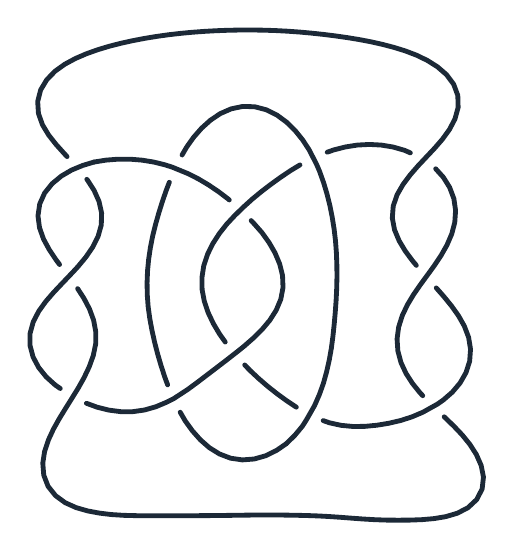}}\\[.3ex]
{\footnotesize (b) \Lname{UL12-2-01}}
\end{minipage}\hfill
\begin{minipage}[t]{.32\linewidth}\centering
\parbox[c][44mm][c]{\linewidth}{\centering\includegraphics[scale=0.325]{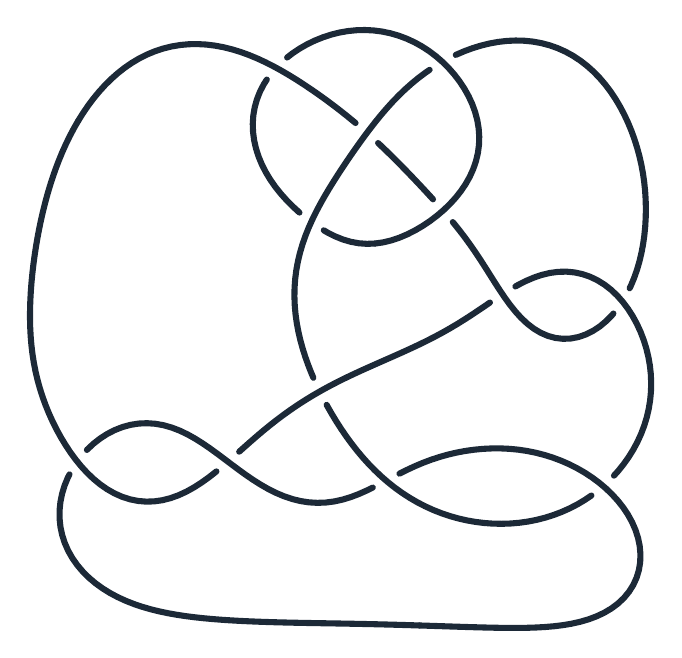}}\\[.3ex]
{\footnotesize (c) \Lname{UL12-3-01}}
\end{minipage}
\caption{The three unlisted links discussed in Proposition~\ref{prop:prime}.}
\label{fig:unlisted}
\end{figure}

Let UL11-3-01, UL12-2-01, and UL12-3-01 denote the links shown in
Figure~\ref{fig:unlisted}(a), (b), and (c), respectively.

\begin{proposition}\label{prop:prime} The three links shown in Figure~\ref{fig:unlisted} are prime and non-split, and none of them is listed in the HT table through 12 crossings.

\end{proposition}

\begin{proof} Using SnapPy \cite{SnapPy}, we verify that the exteriors of all three links are hyperbolic. Hence the links are prime and non-split.

We compare their Jones polynomials with those of the other links in our table with up to 12 crossings, allowing for mirror images, an overall sign, and a monomial factor. The Jones polynomials of UL11-3-01 and UL12-2-01 distinguish them from all other links in this range.

For UL12-3-01, the only remaining candidates are L10a139 and L12n1729. Both have absolute pairwise linking numbers 0, 2, and 2, whereas those of UL12-3-01 are 0, 0, and 0. Thus UL12-3-01 is distinct from both links.

These comparisons distinguish the three links from every link listed in the HT table through 12 crossings. Instructions for reproducing the comparisons are given in the supplementary material.
\end{proof}

The diagrams in Figure~\ref{fig:unlisted} have 11, 12, and 12 crossings,
respectively. The above comparisons show that each of these diagrams is minimal.

\begin{remark}\label{rem:exteriors} Each of the three links in Figure~\ref{fig:unlisted} has an exterior homeomorphic to that of a link in the HT table:

\begin{itemize}
\item UL11-3-01 and L11n353;
\item UL12-2-01 and L12n95;
\item UL12-3-01 and L9a53.
\end{itemize}

For each pair, the verified isometry signatures agree when peripheral
curves are omitted and differ when those curves are retained
\cite{SnapPy}. The component knot types also distinguish the links:
their respective multisets are $(3_1,0_1,0_1)$ versus $(0_1,0_1,0_1)$,
$(8_5,0_1)$ versus $(8_{21},0_1)$, and $(4_1,0_1,0_1)$ versus
$(0_1,0_1,0_1)$. Thus each pair consists of distinct links with
homeomorphic exteriors. This explains why peripheral information is
needed to distinguish links using their exteriors, as in
Section~\ref{sec:construction}.

\end{remark}

\subsection{Duplicate and nonminimal
entries}\label{duplicate-and-nonminimal-entries}

We first give four examples of duplicate or nonminimal entries in the HT table at 11 and 12 crossings.

\begin{proposition}\label{prop:isotopy} The following pairs represent equivalent links:

\begin{itemize}
\item L11n432 and the mirror image of L11n437;
\item L12n1816 and L12n1854;
\item L12n1859 and the mirror image of L11n391;
\item L12n1860 and the mirror image of L11n388.
\end{itemize}

\end{proposition}

\begin{figure}[H]\centering
\includegraphics[trim={42.50bp 253.10bp 47.70bp 218.14bp},clip,scale=0.59]{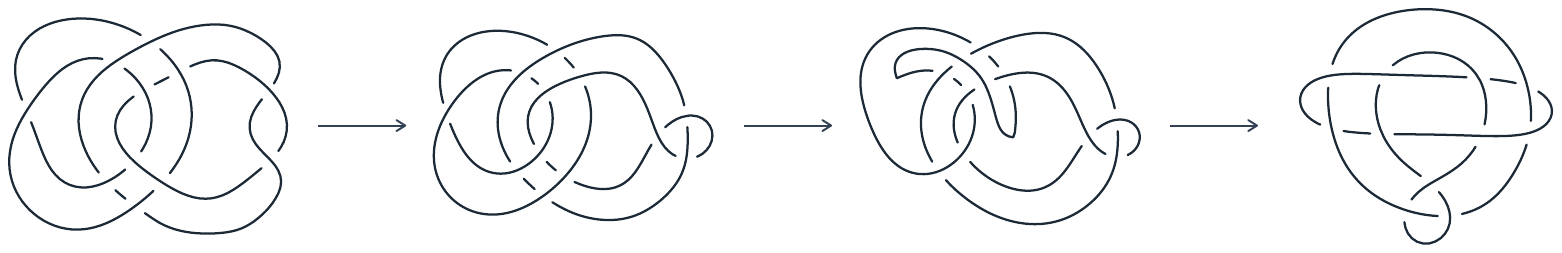}\\[-.1ex]
{\footnotesize (a) \Lname{L11n432} $\cong$ \Lname{L11n437}$^{*}$}\par
\vspace{1.5mm}
\includegraphics[trim={48.41bp 248.19bp 46.63bp 204.67bp},clip,scale=0.44]{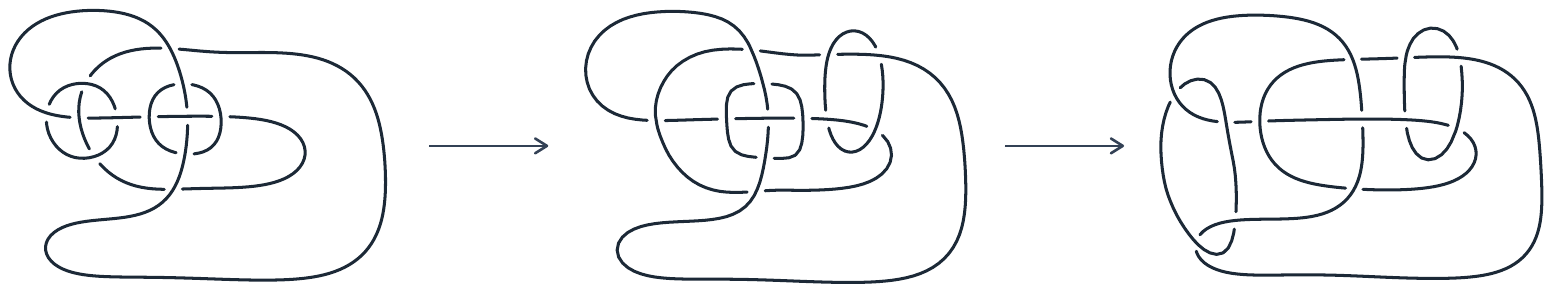}\\[-.1ex]
{\footnotesize (b) \Lname{L12n1816} $\cong$ \Lname{L12n1854}}\par
\vspace{1.5mm}
\includegraphics[trim={71.05bp 235.66bp 65.50bp 191.63bp},clip,scale=0.44]{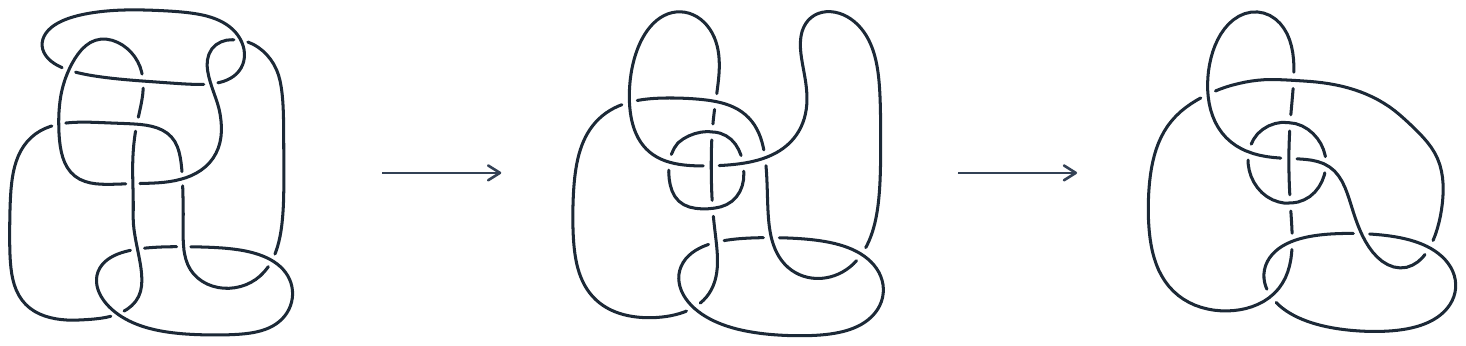}\\[-.1ex]
{\footnotesize (c) \Lname{L12n1859} $\cong$ \Lname{L11n391}$^{*}$}\par
\vspace{1.5mm}
\includegraphics[trim={58.66bp 251.71bp 55.27bp 216.33bp},clip,scale=0.59]{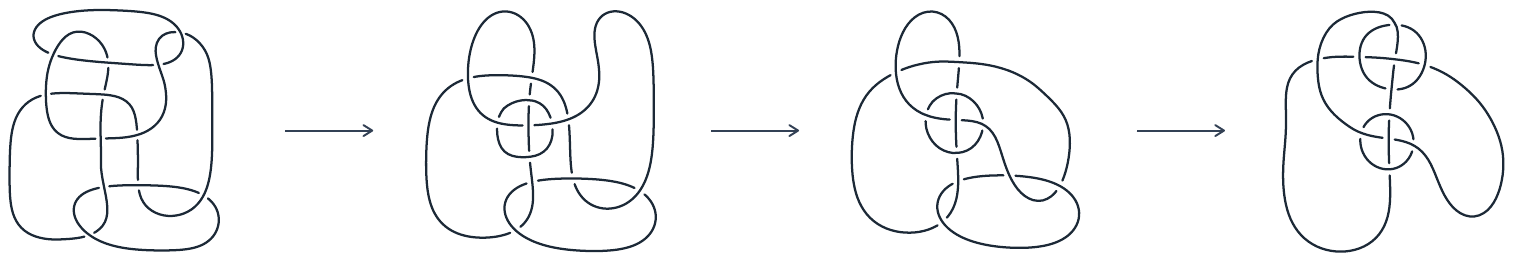}\\[-.1ex]
{\footnotesize (d) \Lname{L12n1860} $\cong$ \Lname{L11n388}$^{*}$}\par
\caption{Diagram transformations showing the four equivalences in Proposition~\ref{prop:isotopy}.}
\label{fig:isotopies}
\end{figure}

\begin{proof} The equivalences follow from the diagram transformations shown in Figure~\ref{fig:isotopies}.
\end{proof}

The first two pairs consist of duplicate entries. The last two show that
L12n1859 and L12n1860 can be represented by diagrams with 11 crossings.

Further duplicate and nonminimal entries were found at 13 and 14
crossings, as summarized in Table~\ref{tab:comparison}.
The complete list of these identifications is given in the accompanying
dataset.

\section{Geometric Classification and Naming
Convention}\label{geometric-classification-and-naming-convention}\label{sec:geometry}

\subsection{Geometric classification and naming
convention}\label{geometric-classification-and-naming-convention-1}

For a link \(L\), let \(E(L)\) denote its exterior. We classify prime
non-split links by the geometric type of \(E(L)\) as follows:

\begin{itemize}
\item h: the interior of $E(L)$ admits a complete hyperbolic metric of finite volume;
\item s: $E(L)$ is Seifert-fibered;
\item j: $E(L)$ is neither hyperbolic nor Seifert-fibered and admits a nontrivial JSJ decomposition \cite{JSJ}.
\end{itemize}

The three types are mutually exclusive and exhaustive: every prime
non-split link belongs to exactly one of h, s, and j. This classification
describes the geometry of the entire link exterior.

\Needspace{12\baselineskip}
\begin{samepage}
Following the notation of Rolfsen and Burton, we introduce the following
naming convention.

\medskip\noindent\textbf{Naming convention.} For a link with \(m\)
components and minimum crossing number \(c\), we assign a name of the form
\[
\boxed{\texttt{\{m\}L\{c\}\{a/n\}\{h/s/j\}\_\{i\}}}.
\]
Here \texttt{a} and \texttt{n} stand for alternating and nonalternating,
respectively, and \texttt{h}, \texttt{s}, and \texttt{j} denote the three
geometric types defined above. The index \(i\) distinguishes links with
the same prefix.

For example, \texttt{2L5ah\_1} denotes an alternating hyperbolic link
with two components and crossing number five.
\end{samepage}

Table~\ref{tab:geometry} gives the numbers of links of
each geometric type with up to 14 crossings.

\begin{table}[htbp]\centering\small
\caption{Numbers of links by crossing number and geometric type.}\label{tab:geometry}
\begingroup
\setlength{\arrayrulewidth}{0.35pt}
\setlength{\tabcolsep}{6pt}
\renewcommand{\arraystretch}{1.12}
\begin{tabular}{|r|rrr|r|}
\hline
$c$ & $h$ & $s$ & $j$ & Total \\
\hline
2 & 0 & 1 & 0 & 1 \\
3 & 0 & 0 & 0 & 0 \\
4 & 0 & 1 & 0 & 1 \\
5 & 1 & 0 & 0 & 1 \\
6 & 4 & 2 & 0 & 6 \\
7 & 8 & 1 & 0 & 9 \\
8 & 25 & 2 & 2 & 29 \\
9 & 78 & 2 & 3 & 83 \\
10 & 277 & 2 & 8 & 287 \\
11 & 986 & 1 & 20 & 1,007 \\
12 & 4,208 & 4 & 63 & 4,275 \\
13 & 18,082 & 1 & 181 & 18,264 \\
14 & 91,127 & 3 & 609 & 91,739 \\
\hline
Total & 114,796 & 20 & 886 & 115,702 \\
\hline
\end{tabular}
\endgroup

\end{table}

Most of the links in our table are hyperbolic. In the following
subsections, we describe the other two types in more detail.

\subsection{Seifert links}\label{seifert-links}

A link whose exterior is Seifert-fibered is called a Seifert link. Burde
and Murasugi classified such links in the 3-sphere \cite{BM,BGH}. In the
prime non-split case, they are unions of fibers of a Seifert fibration
of the 3-sphere.

Although torus links are familiar examples of Seifert links, not every
Seifert link is a torus link. Other examples include certain pretzel
links and torus knots together with their braid axes.

Table~\ref{tab:seifert} lists the Seifert links in our
table with up to 14 crossings, together with their standard models.

\begin{table}[htbp]\centering\small
\caption{Seifert links with up to 14 crossings and their standard models, up to mirror image.}\label{tab:seifert}
\begingroup
\setlength{\arrayrulewidth}{0.35pt}
\setlength{\tabcolsep}{6pt}
\renewcommand{\arraystretch}{1.12}
\begin{tabular}{|l|ll|}
\hline
New name & HT name & Standard model \\
\hline
\texttt{2L2as\_1} & \texttt{L2a1} & $T(2,2)$ \\
\texttt{2L4as\_1} & \texttt{L4a1} & $T(2,4)$ \\
\texttt{2L6as\_1} & \texttt{L6a3} & $T(2,6)$ \\
\texttt{3L6ns\_1} & \texttt{L6n1} & $T(3,3)$ \\
\texttt{2L7ns\_1} & \texttt{L7n1} & $P(-2,2,3)$ \\
\texttt{2L8as\_1} & \texttt{L8a14} & $T(2,8)$ \\
\texttt{3L8ns\_1} & \texttt{L8n3} & $P(-2,2,4)$ \\
\texttt{2L9ns\_1} & \texttt{L9n4} & $P(-2,2,5)$ \\
\texttt{2L9ns\_2} & \texttt{L9n15} & $T(3,2)$ with its braid axis \\
\texttt{2L10as\_1} & \texttt{L10a118} & $T(2,10)$ \\
\texttt{3L10ns\_1} & \texttt{L10n77} & $P(-2,2,6)$ \\
\texttt{2L11ns\_1} & \texttt{L11n44} & $P(-2,2,7)$ \\
\texttt{2L12as\_1} & \texttt{L12a1400} & $T(2,12)$ \\
\texttt{3L12ns\_1} & \texttt{L12n1659} & $P(-2,2,8)$ \\
\texttt{3L12ns\_2} & \texttt{L12n1998} & $T(3,6)$ \\
\texttt{4L12ns\_1} & \texttt{L12n2206} & $T(4,4)$ \\
\texttt{2L13ns\_1} & \texttt{L13n669} & $P(-2,2,9)$ \\
\texttt{2L14as\_1} & \texttt{L14a21812} & $T(2,14)$ \\
\texttt{2L14ns\_1} & \texttt{L14n15038} & $T(3,4)$ with its braid axis \\
\texttt{3L14ns\_1} & \texttt{L14n46789} & $P(-2,2,10)$ \\
\hline
\end{tabular}
\endgroup

\end{table}

Here \(T(p,q)\) and \(P(a,b,c)\) denote torus links and pretzel links,
respectively. By \(T(p,q)\) with its braid axis, we mean the union of
the closure of the standard \(p\)-strand braid
\((\sigma_1\cdots\sigma_{p-1})^q\) and its braid axis.

For \(n\geq3\), the pretzel link \(P(-2,2,n)\) can also be described as
\(T(2,n)\) together with its two-strand braid axis \cite[Section 3 and Proposition 3.2]{BGH}.

\subsection{Examples of JSJ decompositions}\label{links-with-nontrivial-jsj-decompositions}

The JSJ decomposition of a link exterior is obtained by cutting the
exterior along a minimal collection of disjoint essential tori into
Seifert-fibered and atoroidal pieces \cite{JSJ}. For links of type j,
this collection is nonempty.

We illustrate this type by the following example.

\paragraph{Example 1.}

The link \texttt{4L8nj\_1} (L8n8 in the HT table) is obtained by taking
two zero-framed parallels of each component of the Hopf link.

\begin{figure}[H]\centering
\includegraphics[scale=0.377]{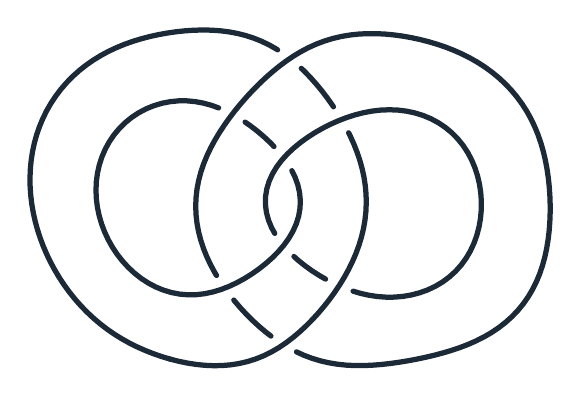}
\caption{The link \texttt{4L8nj\_1} (\Lname{L8n8} in the HT table).}
\label{fig:l8n8-jsj}
\end{figure}

Let \(F\) be a pair of pants. The standard Heegaard torus separates the
exterior into two pieces, each homeomorphic to \(F\times S^1\).

Each piece is a solid torus with neighborhoods of two parallel cores
removed. Its boundary tori are incompressible, and neither piece is a
boundary collar; thus the separating torus is essential. The two pieces
are Seifert-fibered, but their regular fiber slopes on the separating
torus intersect once. Hence the fibrations do not extend across this
torus. The two pieces are maximal Seifert pieces \cite{CFMT}.

The separating torus is therefore the unique JSJ torus up to
isotopy. Thus \texttt{4L8nj\_1} is of type j.

The existence of an essential torus in a link exterior does not,
however, imply that its JSJ decomposition is nontrivial.

\paragraph{Example 2.}

Consider the torus link \(T(4,4)\), which is named \texttt{4L12ns\_1} in
our table.

\begin{figure}[H]\centering
\includegraphics[trim={58.99bp 225.63bp 62.02bp 162.83bp},clip,scale=0.335]{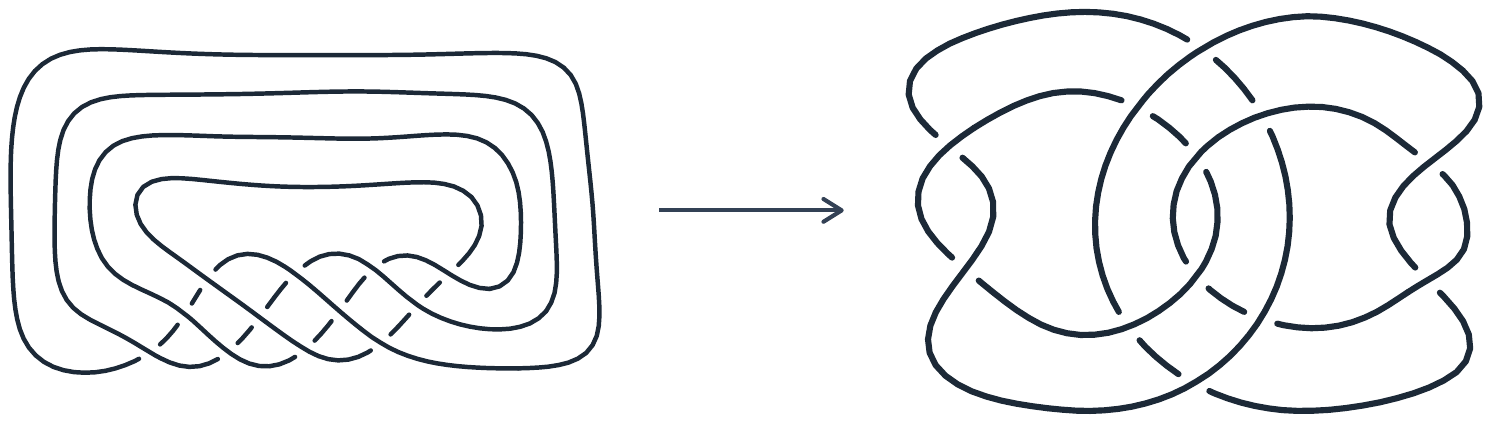}
\caption{The torus link $T(4,4)$ (\texttt{4L12ns\_1}).}
\label{fig:t44-essential}
\end{figure}

Its exterior is homeomorphic to \(F_4\times S^1\), where \(F_4\) is a
sphere with four boundary components. A simple closed curve in \(F_4\)
separating the boundary components into two pairs gives an essential
torus in the exterior.

Nevertheless, the entire exterior is Seifert-fibered, and its JSJ
decomposition is trivial. Thus \(T(4,4)\) is of type s, not j.

These two examples illustrate the distinction between types s and j in
our naming convention.

\section{Construction of the Link Tables}\label{construction-of-the-link-tables}\label{sec:construction}

The proof of Theorem~\ref{thm:classification} has two parts. We show that the table
covers all link types under consideration and that its rows represent distinct
prime non-split links. Neither argument assumes completeness of the HT table.
References to Parts~II--V are to the materials in
Section~\ref{computational-tools-and-reproducibility}.

\subsection{Enumeration of link diagrams}\label{enumeration-of-link-diagrams}

Removing the over- and undercrossing information from a diagram gives its shadow.
For a minimum-crossing diagram of a prime non-split link, the shadow is connected.
Its dual is a simple quadrangulation of the sphere. Indeed, a 4-valent graph has no
bridges. Two parallel dual edges would form a circle meeting the diagram twice,
with crossings on both sides. By primeness, one side would contain only an
unknotted arc, which we could replace by a crossing-free arc, contradicting
minimality. A monogon would likewise contradict minimality.

For $n$ crossings we use plantri~\cite{Plantri} (version 5.8) to generate simple
quadrangulations with $n+2$ vertices. On the corresponding shadows we consider
crossing assignments up to symmetries of the embedded graph and simultaneous
reversal of all crossings. We discard assignments that allow an immediate reduction
by a type~II Reidemeister move. For a related enumeration of knots, see
Burton~\cite[Section~3.1]{Burton}.

\subsection{Identifying diagrams}\label{representation-and-manipulation-of-link-diagrams}

We encode each crossing by an ordered quadruple of edge labels in a planar diagram
(PD) code. To identify two diagrams, we record moves such as Reidemeister moves and
flypes, together with an isomorphism of the resulting diagrams, allowing mirror
images. Alternatively, we use a homeomorphism of exteriors carrying every meridian
slope to a meridian slope. A single map must satisfy this condition on all boundary
tori. It extends over the meridional fillings and hence identifies the links under
our convention.

\subsection{Coverage and distinctness}\label{reduction-and-identification-of-links}

Fix the number $m\geq 2$ of components and a crossing bound $0\leq n\leq 14$. Let
$R_{m,n}$ be the set of rows whose diagrams have $m$ components and at most $n$
crossings. We do not yet assume that these diagrams are minimal.

We take one node for each surviving orbit of crossing assignments. Edges record
identifications of diagrams. For example, for seven components and 14 crossings,
nine nodes lead to four rows. Nodes 0 and 4 reach \Lname{7L14nh\_2} along the paths
$0\to4\to6$ and $4\to6$, respectively (Part~IV, Figure~2.2).

The recorded paths account for all 91,899,157 nodes across 17 domains. Of these,
2,390,651 lead to listed diagrams at the same crossing number, 89,501,044 lead to
diagrams with fewer crossings, and 7,462 represent split links. No node remains
open. For a minimum-crossing diagram of a non-split link, only the first outcome is
possible. Thus every prime non-split $m$-component link of crossing number at most
$n$ is represented in $R_{m,n}$. The resulting upper bound of $|R_{m,n}|$ relies on
exhaustive enumeration, correct identification of the inputs, and the validity of
the recorded paths and their endpoints (Part~IV, Chapter~2). Summing over $m$ at
$n=14$ gives an upper bound of 115,702.

To distinguish rows, we first compare the number of components, the multiset of
absolute pairwise linking numbers and the Kauffman bracket of the whole link. We
compare brackets up to multiplication by $\pm A^r$ and substitution of $A^{-1}$ for
$A$. We next compare the multiset of component brackets and then test whether a
single permutation of the components matches the matrices of absolute linking
numbers and the brackets of all nonempty proper sublinks.

For $p=3,5,7$ in turn, we count all homomorphisms from the link group to
$\mathrm{AGL}(1,\mathbb F_p)$, the group of affine maps $x\mapsto ax+b$ with $a\ne
0$. We count conjugate homomorphisms separately. Agreement in all eight tests
leaves 9,710 pairs to distinguish. None of these tests is used to infer equivalence
from equality.

For hyperbolic links we use SnapPy~\cite{SnapPy} to compute isometry signatures
with peripheral data. See also Faullin~\cite{Faullin} for an approach using
SnapPea. By rigidity, an equivalence of links induces an isometry preserving the
meridian slopes, possibly reversing orientation. Conversely, such an isometry
extends over the fillings. The full signature records the isometry class with these
meridian slopes. As the examples in Section~\ref{unlisted-links} show, homeomorphic
exteriors alone do not suffice.

For 114,422 of the 114,796 hyperbolic representatives we used the SnapPy 3.3.2
routine \texttt{isometry\_signature} with \texttt{verified=True},
\texttt{of\_link=True} and \texttt{ignore\_orientation=True}. This count includes
five retries and five changes of triangulation. In seven further cases, local
certificates determine which faces disappear when the tetrahedra are combined into
canonical cells. For these cases and the procedures used for the remaining 367
representatives, see Part~IV, Sections~3.1--3.2. The signature comparisons rely on
complete finite-volume hyperbolic structures, canonical retriangulations and the
transport of peripheral curves. Checking the stored signatures against the input
records does not repeat these geometric computations.

Of the 9,710 pairs, 9,659 differ in the triangulation part of the signature and 50
more differ in the peripheral decoration alone. In the last pair, the exterior of
\Lname{2L13nj\_29} contains an essential torus, whereas that of \Lname{2L14nh\_383}
is hyperbolic and hence atoroidal (Part~IV, Section~5.3).

\subsection{Geometric classification and minimality}\label{geometric-classification}

Hyperbolicity implies primeness and non-splitness. For the 906 nonhyperbolic
representatives we use linking numbers and bracket product formulas to exclude
splitting spheres and decomposing spheres with other components on both sides. We
exclude local knots by factoring the component knots and testing bracket
divisibility (Part~IV, Section~4.1).

We identify the 20 Seifert links with torus links or torus links together with
their braid axes. For each of the other 886 links, a tangle or annulus construction
exhibits an essential torus, and we exclude the possible Seifert models using the
classification of Seifert links~\cite{BM,BGH,Budney}. This determines the geometric
type without computing the full JSJ decomposition.

Thus the rows in $R_{m,n}$ give $|R_{m,n}|$ distinct prime non-split link types,
attaining the upper bound for each $m$ and $n$. If a link listed with $n$ crossings
had a diagram with fewer crossings, the same type would already occur in
$R_{m,n-1}$, contradicting distinctness in $R_{m,n}$. This proves minimality.

\subsection{Comparison with the HT table and reproducibility}\label{computational-tools-and-reproducibility}

For each of the 120,574 HT entries we identify its diagram with a listed
representative as in Section~\ref{representation-and-manipulation-of-link-diagrams}
(see Part~IV, Chapter~6). We set aside the 273 nonminimal entries. Each of their
targets also has an HT name at its minimum crossing number. Among the remaining
entries, $k$ names for one row contribute $k-1$ duplicates to
Table~\ref{tab:comparison}. For example, L13n518, L13n1017 and L13n1106 all map to
\Lname{2L13nh\_3211} and contribute two duplicates. Removing the 4,602 excess names
leaves 115,699 distinct types. The three rows outside the image are the unlisted
links of Section~\ref{unlisted-links}.

See \url{https://github.com/kengokishimoto-math/new-link-table},
\href{https://github.com/kengokishimoto-math/new-link-table/releases/tag/v2.0.0}{release
v2.0.0}, for the tables, certificates and verification programs. Part~II
(Chapter~12) states the computational assumptions. Parts~III and IV describe the
algorithms and certificates. Part~V distinguishes checks using the supplied data
from those requiring external inputs.

\FloatBarrier
\section*{Acknowledgments}

The author would like to thank Taizo Kanenobu and Toshio Sumi for inspiring this research
and for their assistance in verifying some of the computations. The author also thanks
Tetsuya Abe, In Dae Jong, and Tatsuya Tsukamoto for their valuable comments and
encouragement throughout this work.

\section*{Use of generative AI}

The author formulated the research questions and chose the overall strategy. ChatGPT (OpenAI) provided substantial assistance in developing and implementing the computational methods described in Section 4, performing and checking computations, reviewing the literature, examining mathematical arguments, and preparing the manuscript. The author takes full responsibility for the content of this article.

\par\medskip
\noindent{\small
Department of Mathematics, Osaka Institute of Technology, 5-16-1 Omiya, Asahi-ku, Osaka\\
535-8585, Japan\\
\textit{Email address:} \href{mailto:kengo.kishimoto@oit.ac.jp}{\nolinkurl{kengo.kishimoto@oit.ac.jp}}\par}
\end{document}